\documentclass[12pt,a4paper]{amsart}

\usepackage{amsmath,amssymb,amsthm}
\usepackage{hyperref}
\usepackage{xcolor}
\newtheorem{theorem}{Theorem}[section]
\newtheorem{proposition}[theorem]{Proposition}
\newtheorem{lemma}[theorem]{Lemma}
\newtheorem{corollary}[theorem]{Corollary}
\theoremstyle{definition}
\newtheorem{definition}[theorem]{Definition}
\newtheorem{example}[theorem]{Example}
\theoremstyle{remark}
\newtheorem{remark}[theorem]{Remark}
\newcommand{\R}{\mathbb{R}}
\newcommand{\tr}{\operatorname{tr}}
\newcommand{\Hess}{\operatorname{Hess}}
\newcommand{\grad}{\operatorname{grad}}

\title[Harmonic pairs of maps between Riemannian Manifolds]
{ Harmonic pairs of maps between Riemannian Manifolds}
\author{Ferdinand ~KOUDJO}
\address{Faculé des Sciences  et TechniquesUniversité d'Abomey Calavi }
\author{Leonard ~TODJIHOUNDE}\address{Institut de Mathématiques et des Sciences Physiques/Université d'Abomey Calavi}


\begin{document}
	
	\maketitle
	
	\begin{abstract}
		Let $\varphi,\psi\colon(M,g)\to(N,h)$ be two smooth maps between the Riemannian
		manifolds $(M, g)$ and $(N , h)$ with $| d\varphi |  > | d\psi| > 0$ on $M$, where $|d\varphi|^2 := \operatorname{trace}_g (\varphi^*h)$ and $|d \psi|^2 := \operatorname{trace}_g (\psi^*h)$ are the squared Hilbert--Schmidt norms of $d\varphi$ and $d\psi$ induced by the metrics $g$ and $h$ on the bundles $T^*M \otimes \varphi^{-1}TN$ and $T^*M \otimes \psi^{-1}TN$ respectively. \\We introduce the coupled logarithmic energy $E_{\mathrm{log}}(\varphi,\psi)$ for pairs $(\varphi , \psi)$ by:
		$$E_{\mathrm{log}}(\varphi,\psi) =
		\displaystyle\frac12\int_M |d\varphi|^2
		\log\left(\frac{|d\varphi|^2}{|d\psi|^2}\right)\,dv_g$$ and we compute the Euler-Lagrange system of the coupled logarithmic energy functional $E_{\mathrm{log}}$, that characterizes its critical
		pairs, called \emph{harmonic pairs}. We have constructed some examples of  a harmonic pairs.
		Finally, we establish Bochner--Weitzenb\"ock type formulas and  integral formulas .	\end{abstract}

	\section{Introduction} \label{sec:intro}
	
	\noindent 
	\noindent The theory of harmonic maps between Riemannian manifolds originates in
	the work of Eells and Sampson \cite{EellsSampson1964} as a generalization of the
	notions of harmonic functions and geodesics (see also
	\cite{EellsLemaire1978,Sampson1978}). Given two Riemannian manifolds $(M,g)$ and
	$(N,h)$, a smooth map $\varphi\colon (M,g)\to (N,h)$ is called harmonic when it
	is a critical point of the Dirichlet energy
	\[
	E(\varphi)=\frac12\int_M |d\varphi|^2\,dv_g .
	\]
	The associated Euler--Lagrange equation is the vanishing of the tension field
	$\tau(\varphi)=\operatorname{tr}_g(\nabla d\varphi)$. The Bochner--Weitzenb\"ock
	formula for the energy density is the main tool for vanishing and rigidity
	theorems for harmonic maps
	\cite{Lichnerowicz1970,SchoenYau1976,EellsSampson1964}. The notion of
	$F$-harmonic maps, introduced in \cite{Ara1999} by considering a weighted energy
	functional, generalizes the classical notion of harmonic maps; their stability
	and instability were studied in \cite{AraInstability2001,AraStability2001}.
	
	In this paper we introduce a functional of a different nature, which couples
	\emph{two} maps. Let $\varphi,\psi\colon(M,g)\to(N,h)$ be smooth maps and set
	\[
	u=|d\varphi|^2,\qquad w=|d\psi|^2 .
	\]
	For pairs satisfying $u > w>0$ on $M$, we define the \emph{coupled logarithmic
		energy}
	\begin{equation}\label{eq:Erel-intro}
		E_{\mathrm{log}}(\varphi,\psi)=\frac12\int_M u\log\left(\frac uw\right)dv_g ,
	\end{equation}
which represents a relative Dirichlet energy, structurally analogous to the Kullback-Leibler divergence (relative entropy) applied pointwise to the energy densities of two maps. For fixed $\psi$, it is an $F$-type energy in which
	the function $F$ depends on the point of $M$ through $w$. We write
	\[
	q=\log\frac uw
	\]
	for the \emph{coupled logarithmic energy ratio}.
	
	Our first result (Theorem~\ref{thm:coupled-system}) is the computation of the
	first variation of $E_{\mathrm{log}}$ with respect to $\varphi$ and to $\psi$.
	The critical pairs, called \emph{harmonic pairs}, are the solutions of the
	system
	\begin{equation}\label{eq:system-intro}
		\begin{cases}
			(1+q)\,\tau(\varphi)+d\varphi(\grad_g q)=0,\\[2pt]
			\tau(\psi)+d\psi(\grad_g q)=0,
		\end{cases}
	\end{equation}
	where $\grad_g$ is the gradient with respect to $g$. 
\medskip
\noindent The paper is organized as follows. Section~\ref{sec:prelim} gives some
preliminaries. In Section~\ref{sec:coupled} we introduce the coupled logarithmic energy,
derive its first variation, define harmonic pairs, and establish their basic properties
(Remark~\ref{rem:converse-diagonal} and proposition~\ref{prop:one-implies-both}). We also give
two harmonic maps that do \emph{not} form a harmonic pair (Example~\ref{ex:not-pair}).
In Section~\ref{sec:example} we construct an example of harmonic pairs in which \emph{neither} map is
harmonic (Example~\ref{ex:both-nonharmonic}), and give a harmonic pair provide of two harmonic maps  (Example~\ref{ex:nonconstant-q}). In Section~\ref{sec:bochner}
we extend the Bochner--Weitzenb\"ock formula to harmonic pairs, obtaining formulas for $w$,
$u$ and $q$ (Propositions~\ref{prop:bochner-w},~\ref{prop:bochner-u}, Corollary~\ref{cor:bochner-q}),
integral formulas on compact manifolds without boundary
(Propositions~\ref{prop:integrated-w},~\ref{prop:integrated-u}) and some consequences of these integral formulas  (Corollaries~\ref{cor:conformal-psi},~\ref{cor:conformal-phi}).
We close this work with a conclusion in Section~\ref{sec:conclusion}.

	\section{Preliminaries}
	\label{sec:prelim}
	
	Throughout this article, $(M,g)$ and $(N,h)$ denote smooth Riemannian manifolds of dimensions $m$ and $n$ respectively. Unless stated otherwise, all maps considered are of class $\mathcal C^\infty$. We write $\nabla^M$ and $\nabla^N$ for the Levi-Civita connections of $(M,g)$ and $(N,h)$.
	\\
	Let
	\(
	\varphi\colon (M,g)\longrightarrow(N,h)
	\)
	be a smooth map. The differential of $\varphi$ is a section of the bundle
	\[
	T^*M\otimes\varphi^{-1}TN.
	\]
	The connection $\nabla^N$ induces a pull-back connection $\nabla^\varphi$ on $\varphi^{-1}TN$.
	
	The second covariant differential of $\varphi$ is defined by
	\[
	(\nabla d\varphi)(X,Y)
	=
	\nabla^\varphi_X(d\varphi(Y))
	-
	d\varphi(\nabla^M_XY),
	\]
	for vector fields $X,Y$ on $M$. It is tensorial in $X$ and $Y$.
	
	The tension field of $\varphi$ is the trace of $\nabla d\varphi$:
	\begin{equation}
		\label{eq:tension-classique}
		\tau(\varphi)
		=\operatorname{tr}_g(\nabla d\varphi)
		=\sum_{i=1}^m(\nabla d\varphi)(e_i,e_i).
	\end{equation}

	\begin{definition}[\cite{BairWood2003} Harmonic map]
		\label{def:harmonic}
		The map $\varphi$ is called \emph{harmonic} if
		\[
		\tau(\varphi)=0.
		\]
	\end{definition}
	
	The equation $\tau(\varphi)=0$ is the Euler--Lagrange equation of the Dirichlet energy
	\begin{equation}
		\label{eq:dirichlet-prelim}
		E(\varphi)
		=\frac12\int_M |d\varphi|^2\,dv_g,
	\end{equation}
	where
	\[
	|d\varphi|^2
	=
	\sum_{i=1}^m
	h\bigl(d\varphi(e_i),d\varphi(e_i)\bigr).
	\]

	Let $\Phi\colon(-\varepsilon,\varepsilon)\times M\to N$, $\Phi(t,x)=\varphi_t(x)$, be a smooth variation of $\varphi=\varphi_0$, and let
	\[
	V=
	\left.\frac{\partial\varphi_t}{\partial t}\right|_{t=0}
	\in\Gamma(\varphi^{-1}TN)
	\]
	be its variation vector field.
	
	We denote by $\nabla^\Phi$ the pull-back connection on $\Phi^{-1}TN$ over $(-\varepsilon,\varepsilon)\times M$. If $X$ is a vector field on $M$ independent of $t$, then $[\partial_t,X]=0$, and since $\nabla^N$ is torsion-free, 
	\begin{equation}
		\label{eq:symmetry-prelim}
		\nabla^\Phi_{\partial_t}\bigl(d\varphi_t(X)\bigr)
		=
		\nabla^\Phi_X\left(\frac{\partial\varphi_t}{\partial t}\right).
	\end{equation}

	We recall the classical Bochner--Weitzenb\"ock formula for the energy density of a map. 
	
	\begin{proposition}[Bochner--Weitzenb\"ock formula, \cite{EellsSampson1964,BairWood2003}]
		\label{prop:bochner-general-prelim}
		Let $\phi\colon(M,g)\to(N,h)$ be a smooth map with energy density $u_\phi=|d\phi|^2 = \displaystyle\sum_{i=1}^m h\big(d\phi(e_i), d\phi(e_i)\big)$ for a local orthonormal frame $\{e_i\}$ on $M$. Then
		\begin{equation}
			\label{eq:bochner-general}
			\dfrac12\Delta u_\phi = |\nabla d\phi|^2 + \mathrm{Ric}^M(d\phi,d\phi) - R^N(d\phi,d\phi,d\phi,d\phi) + h\big(\nabla^\phi\tau(\phi), d\phi\big),
		\end{equation}
		where
		\begin{itemize}
			\item $|\nabla d\phi|^2 = \displaystyle\sum_{i,j=1}^m h\big((\nabla d\phi)(e_i, e_j), (\nabla d\phi)(e_i, e_j)\big)$,
			\item $\mathrm{Ric}^M(d\phi,d\phi) = \displaystyle\sum_{i=1}^m h\big(d\phi(\mathrm{Ric}^M(e_i)), d\phi(e_i)\big)$,
			\item $R^N(d\phi,d\phi,d\phi,d\phi) = \displaystyle\sum_{i,j=1}^m h\big(R^N(d\phi(e_i),d\phi(e_j))d\phi(e_j), d\phi(e_i)\big)$,
			\item $h\big(\nabla^\phi\tau(\phi), d\phi\big) = \displaystyle\sum_{i=1}^m h\big(\nabla^\phi_{e_i}\tau(\phi), d\phi(e_i)\big)$,
			\item $\Delta u_\phi=\mathrm{div}(\grad_gu_\phi)$.
		\end{itemize}
	\end{proposition}
\begin{lemma}\cite{Baird2008,BairWood2003}
	\label{lem:sym}
	For every smooth map $\varphi\colon(M,g)\to(N,h)$ and every $X\in\Gamma(TM)$,
	\[
	\sum_{i=1}^m h\bigl((\nabla d\varphi)(X,e_i),d\varphi(e_i)\bigr)=\tfrac12X(|d\varphi|^2).
	\]for a local orthonormal frame $\{e_i\}_{i=1}^m$ of $M$
\end{lemma}
\begin{lemma}\cite{Baird2008,BairWood2003}
	\label{lem:divB}
	For every smooth map $\varphi\colon(M,g)\to(N,h)$ and every $X\in\Gamma(TM)$,
	\begin{equation}
		\label{eq:div-B}
		(\operatorname{div}B_\varphi)(X)
		=h\bigl(\tau(\varphi),d\varphi(X)\bigr)+\tfrac12X(|d\varphi|^2),
	\end{equation}
	where $(\operatorname{div}B_\varphi)(X)=\displaystyle\sum_{i=1}^m(\nabla^M_{e_i}B_\varphi)(e_i,X)$ for a local orthonormal frame $\{e_i\}_{i=1}^m$ of $M$
\end{lemma}

\section{Coupled logarithmic energy functional}\label{sec:coupled}
	\begin{definition}[Logarithmic energy functional]
		\label{def:Erel}
		Let $\varphi,\psi\colon(M,g)\to(N,h)$ be smooth maps  with
		$|d\varphi| >|d\psi|>0$ everywhere on $M$. The   logarithmic energy functional is defined by
		\begin{equation}
			\label{eq:Erel-def}
			E_{\mathrm{log}}(\varphi,\psi) := \frac{1}{2} \int_M |d\varphi|^2 \log\left(\frac{|d\varphi|^2}{|d\psi|^2}\right) dv_g.
		\end{equation}
	\end{definition}

	\begin{theorem}[First variation of $E_{\mathrm{log}}$]
		\label{thm:coupled-system}
		Let $\varphi,\psi\colon(M,g)\to(N,h)$ with $|d\varphi|>|d\psi|>0$, and $q=\log\bigl(\dfrac{|d\varphi|^2}{|d\psi|^2}\bigr)$. 
		
		Let $\Phi(t,x)=\varphi_t(x)$, $|t|<\varepsilon$, be a smooth variation of $\varphi$, with variation vector field
		\[
		V=
		\left.\frac{\partial\varphi_t}{\partial t}\right|_{t=0}.
		\]
		
		Let $\Psi(s,x)=\psi_s(x)$, $|s|<\varepsilon$, be a smooth variation of $\psi$, with variation vector field
		\[
		W=
		\left.\frac{\partial\psi_s}{\partial s}\right|_{s=0}.
		\]
		
		Assume that $V$ and $W$ have compact support on $M$. Then:
		\begin{align}
			\left.\frac{d}{dt}\right|_{t=0}E_{\mathrm{log}}(\varphi_t,\psi)
			&=-\int_M h\bigl(\tau_{\mathrm{log}}^\varphi(\varphi;\psi),V\bigr)\,dv_g,
			\label{eq:firstvar-phi}\\
			\left.\frac{d}{ds}\right|_{s=0}E_{\mathrm{log}}(\varphi,\psi_s)
			&=\int_M \frac{u}{w}\,h\bigl(\tau_{\mathrm{log}}^\psi(\psi;\varphi),W\bigr)\,dv_g,
			\label{eq:firstvar-psi}
		\end{align}
		where
		\begin{align}
			\tau_{\mathrm{log}}^\varphi(\varphi;\psi)
			&=(1+q)\,\tau(\varphi)+d\varphi(\grad_g q),
			\label{eq:tau-phi}\\
			\tau_{\mathrm{log}}^\psi(\psi;\varphi)
			&=\tau(\psi)+d\psi(\grad_g q),
			\label{eq:tau-psi}
		\end{align}
		where $u=|d\varphi|^2$ and $w=|d\psi|^2$.
	\end{theorem}
	\begin{proof}Let $\{e_1,e_2,\cdots,e_m\}$ be a local orthonormal frame on $M$.\\
		\noindent\emph{Variation in $\varphi$, with $\psi$ fixed.}
		
		Set $u_t=|d\varphi_t|^2$, $u=u_0=|d\varphi|^2$ and $w=|d\psi|^2$.  By definition,
		\[
		u_t
		=
		\sum_{i=1}^m
		h\bigl(d\varphi_t(e_i),d\varphi_t(e_i)\bigr).
		\]
		Since $\nabla^\Phi$ is compatible with $h$,
		\begin{align*}
			\frac{d}{dt}u_t=&
			\sum_{i=1}^m
			\Bigl[
			h\bigl(\nabla^\Phi_{\partial_t}\,d\varphi_t(e_i),\,d\varphi_t(e_i)\bigr)
			+
			h\bigl(d\varphi_t(e_i),\,\nabla^\Phi_{\partial_t}\,d\varphi_t(e_i)\bigr)
			\Bigr]\\
			=&
			2\sum_{i=1}^m
			h\bigl(\nabla^\Phi_{\partial_t}\,d\varphi_t(e_i),\,d\varphi_t(e_i)\bigr),
		\end{align*}
		By the symmetry \eqref{eq:symmetry-prelim},
		\[
		\nabla^\Phi_{\partial_t}\bigl(d\varphi_t(e_i)\bigr)
		=
		\nabla^\Phi_{e_i}\!\left(\frac{\partial\varphi_t}{\partial t}\right),
		\]
		so that
		\[
		\frac{d}{dt}u_t
		=
		2\sum_{i=1}^m
		h\left(
		\nabla^\Phi_{e_i}\!\left(\frac{\partial\varphi_t}{\partial t}\right),
		\,d\varphi_t(e_i)
		\right).
		\]
		Evaluating at $t=0$, where $\varphi_0=\varphi$, $d\varphi_0(e_i)=d\varphi(e_i)$, $\nabla^\Phi=\nabla^\varphi$ and $\left.\dfrac{\partial\varphi_t}{\partial t}\right|_{t=0}=V$, we obtain
		\[
		\left.\frac{d}{dt}\right|_{t=0}u_t
		=
		2\sum_{i=1}^m
		h\bigl(\nabla^\varphi_{e_i}V,d\varphi(e_i)\bigr).
		\]
		
		Since $\psi$ is fixed, $w=|d\psi|^2$ is independent of $t$, and
		\[
		E_{\mathrm{log}}(\varphi_t,\psi)=\frac12\int_M u_t\log u_t\,dv_g-\frac12\int_M u_t\log w\,dv_g.
		\]
		\[
		\left.\frac{d}{dt}\right|_{t=0}(u_t\log u_t)=(1+\log u)\left.\frac{d}{dt}\right|_{t=0}u_t,
		\qquad
		\left.\frac{d}{dt}\right|_{t=0}(u_t\log w)=\log w\left.\frac{d}{dt}\right|_{t=0}u_t.
		\]
		Setting $f=1+\log u-\log w=1+q$, we get
		\[
		\left.\frac{d}{dt}\right|_{t=0}E_{\mathrm{log}}(\varphi_t,\psi)
		=\int_M f\sum_{i=1}^m h\bigl(\nabla^\varphi_{e_i}V,d\varphi(e_i)\bigr)\,dv_g.
		\]
		
		Consider the $1$-form $\beta$ on $M$ defined by
		\[
		\beta(X)=f\,h\bigl(V,d\varphi(X)\bigr),\qquad X\in TM.
		\]
		Then $\beta(e_i)=f\,h(V,d\varphi(e_i))$, and
		\[
		\begin{aligned}
			\operatorname{div}_g\beta
			&=\sum_{i=1}^m(\nabla^M_{e_i}\beta)(e_i)
			=\sum_{i=1}^m\bigl[e_i(\beta(e_i))-\beta(\nabla^M_{e_i}e_i)\bigr]\\
			&=\sum_{i=1}^m\Bigl[e_i(f)\,h(V,d\varphi(e_i))+f\,e_i\bigl[h(V,d\varphi(e_i))\bigr]-f\,h(V,d\varphi(\nabla^M_{e_i}e_i))\Bigr]\\
			&=\sum_{i=1}^m\Bigl[e_i(f)\,h(V,d\varphi(e_i))+f\,h(\nabla^\varphi_{e_i}V,d\varphi(e_i))+f\,h(V,\nabla^\varphi_{e_i}(d\varphi(e_i)))\\
			&\qquad-f\,h(V,d\varphi(\nabla^M_{e_i}e_i))\Bigr]\\
			&=h\bigl(V,d\varphi(\grad_g f)\bigr)+f\sum_{i=1}^m h\bigl(\nabla^\varphi_{e_i}V,d\varphi(e_i)\bigr)+f\,h\bigl(V,\tau(\varphi)\bigr),
		\end{aligned}
		\]
		
		Since  $V$ has compact support, the divergence theorem gives $\displaystyle\int_M\operatorname{div}_g\beta\,dv_g=0$, hence
		\[
		\int_M f\sum_{i=1}^m h\bigl(\nabla^\varphi_{e_i}V,d\varphi(e_i)\bigr)\,dv_g
		=-\int_M h\bigl(V,f\tau(\varphi)+d\varphi(\grad_g f)\bigr)\,dv_g.
		\]
		Since $f=1+q$ and $\grad_g f=\grad_g q$, we obtain
		\[
		\left.\frac{d}{dt}\right|_{t=0}E_{\mathrm{log}}(\varphi_t,\psi)
		=-\int_M h\bigl(V,(1+q)\tau(\varphi)+d\varphi(\grad_g q)\bigr)\,dv_g,
		\]
		which is exactly \eqref{eq:firstvar-phi}--\eqref{eq:tau-phi}.
		
		\noindent\emph{Variation in $\psi$, with $\varphi$ fixed.}
		
		Set $w_s=|d\psi_s|^2$, $w=w_0=|d\psi|^2$. The same computation as above, with the pull-back connection $\nabla^\Psi$ along $\Psi(s,x)=\psi_s(x)$ (which restricts to $\nabla^\psi$ at $s=0$), gives
		\[
		\left.\frac{d}{ds}\right|_{s=0}w_s
		=
		2\sum_{i=1}^m
		h\bigl(\nabla^\psi_{e_i}W,d\psi(e_i)\bigr).
		\]
		
		Since $\varphi$ is fixed, $u=|d\varphi|^2$ is independent of $s$, and
		\[
		E_{\mathrm{log}}(\varphi,\psi_s)
		=
		\frac12\int_M u\log u\,dv_g
		-
		\frac12\int_M u\log w_s\,dv_g.
		\]
		The first term is constant in $s$. For the second,
		$\dfrac{d}{ds}\log w_s=\dfrac{1}{w_s}\dfrac{d}{ds}w_s$, hence
		\[
		\left.\frac{d}{ds}\right|_{s=0}E_{\mathrm{log}}(\varphi,\psi_s)
		=
		-\frac12\int_M \frac{u}{w}
		\left.\frac{d}{ds}\right|_{s=0}w_s\,dv_g
		=
		-\int_M \frac{u}{w}
		\sum_{i=1}^m
		h\bigl(\nabla^\psi_{e_i}W,d\psi(e_i)\bigr)\,dv_g.
		\]
		
		Define the $1$-form $\gamma$ on $M$ by
		\[
		\gamma(X)=\frac{u}{w}\,h\bigl(W,d\psi(X)\bigr),
		\qquad X\in TM.
		\]
		Then $\gamma(e_i)=\dfrac{u}{w}\,h(W,d\psi(e_i))$, and a direct computation gives
		\[
		\begin{aligned}
			\operatorname{div}_g\gamma
			&=
			\sum_{i=1}^m
			\Bigl[
			e_i\!\left(\frac{u}{w}\right)h(W,d\psi(e_i))
			+
			\frac{u}{w}\,e_i\bigl[h(W,d\psi(e_i))\bigr]
			-
			\frac{u}{w}\,h(W,d\psi(\nabla^M_{e_i}e_i))
			\Bigr]\\
			&=
			h\!\left(W,d\psi\!\left(\grad_g\frac{u}{w}\right)\right)
			+
			\frac{u}{w}\sum_{i=1}^m
			h\bigl(\nabla^\psi_{e_i}W,d\psi(e_i)\bigr)
			+
			\frac{u}{w}\,h\bigl(W,\tau(\psi)\bigr).
		\end{aligned}
		\]
		
		Since $W$ has compact support,
		$\displaystyle\int_M\operatorname{div}_g\gamma\,dv_g=0$, so
		\[
		\int_M \frac{u}{w}
		\sum_{i=1}^m
		h\bigl(\nabla^\psi_{e_i}W,d\psi(e_i)\bigr)\,dv_g
		=
		-\int_M h\!\left(
		W,\,
		\frac{u}{w}\,\tau(\psi)
		+
		d\psi\!\left(\grad_g\frac{u}{w}\right)
		\right)\,dv_g.
		\]

		\[
		\grad_g\frac{u}{w}
		=
		\frac{u}{w}\,\grad_g\log\frac{u}{w}
		=
		\frac{u}{w}\,\grad_g q.
		\]
		Therefore
		\[
		\left.\frac{d}{ds}\right|_{s=0}E_{\mathrm{log}}(\varphi,\psi_s)
		=
		\int_M \frac{u}{w}\,
		h\bigl(\tau(\psi)+d\psi(\grad_g q),W\bigr)\,dv_g.
		\]
		
		Since $\dfrac{u}{w}>0$ on $M$, the vanishing of this expression for every compact supported $W$ is equivalent to
		\[
		\tau(\psi)+d\psi(\grad_g q)=0,
		\]
		which is \eqref{eq:firstvar-psi}--\eqref{eq:tau-psi}.	\end{proof}

\begin{definition}\label{def:harmonic-pair}
	Let $\varphi,\psi\colon(M,g)\to(N,h)$ be smooth maps  with
$|d\varphi|>|d\psi|>0$ everywhere on $M$. Set
	\[
	q=\log\dfrac{|d\varphi|^2}{|d\psi|^2}> 0 .
	\]
	The pair $(\varphi,\psi)$ is called a \emph{harmonic pair} if it satisfies
	\begin{equation}
		\label{eq:system}
		\begin{cases}
			(1+q)\,\tau(\varphi)+d\varphi(\grad_g q)=0,\\[2pt]
			\tau(\psi)+d\psi(\grad_g q)=0,
		\end{cases}
	\end{equation}
\end{definition}	

	\begin{remark}
		\label{rem:converse-diagonal}
		Let $\varphi,\psi\colon(M,g)\to(N,h)$ be classically harmonic maps, Then $(\varphi,\psi)$ is a harmonic pair if and only if
		\[
		d\varphi(\grad_g q)=0
		\qquad\text{and}\qquad
		d\psi(\grad_g q)=0.
		\]	
	\end{remark}
	
	\begin{proof}
		Since $\tau(\varphi)=0$, the first equation of system~\eqref{eq:system} reduces to
		\[
		(1+q)\cdot0+d\varphi(\grad_g q)=d\varphi(\grad_g q).
		\]
		Since $\tau(\psi)=0$, the second equation reduces to
		\[
		0+d\psi(\grad_g q)=d\psi(\grad_g q).
		\]
		Hence system~\eqref{eq:system} holds if and only if  $d\varphi(\grad_g q)=0$ and $d\psi(\grad_g q)=0$.
	\end{proof}
	
\begin{example}
		\label{ex:not-pair}
		Let $M=\{(x,y)\in\R^2 : x^2+y^2>1\}$ and $N=\R$, with the Euclidean metrics, and let
		\[
		\varphi(x,y)=\frac{x^2-y^2}{2},\qquad \psi(x,y)=x .
		\]
		Then $\varphi$ and $\psi$ are harmonic and $|d\varphi|>|d\psi|>0$ on $M$, but $(\varphi,\psi)$ is not a harmonic pair.

\end{example}
\begin{proof}
	Write $r^2=x^2+y^2>1$. We have $\Delta\varphi=0$ and $\Delta\psi=0$, so $\tau(\varphi)=\tau(\psi)=0$. Since $d\varphi=x\,dx-y\,dy$ and $d\psi=dx$,
	\[
	u=|d\varphi|^2=r^2,\qquad w=|d\psi|^2=1,
	\]
	so $u>w>0$ on $M$ and $q=\log(x^2+y^2)>0$. Then
	\[
	\grad_g q=\frac{2}{x^2+y^2}\,(x,y),
	\qquad
	d\psi(\grad_g q)=\frac{2x}{x^2+y^2},
	\qquad
	d\varphi(\grad_g q)=\frac{2(x^2-y^2)}{x^2+y^2}.
	\]
	Since $\tau(\varphi)=\tau(\psi)=0$, Proposition~\ref{rem:converse-diagonal} says that $(\varphi,\psi)$ is a harmonic pair if and only if $d\varphi(\grad_g q)=0$ and $d\psi(\grad_g q)=0$ on $M$. But $d\psi(\grad_g q)\neq 0$ at every point with $x\neq0$ . So the second equation of system~\eqref{eq:system} fails at such points, and $(\varphi,\psi)$ is not a harmonic pair.
\end{proof}
This example~\ref{ex:not-pair} shows that two harmonic maps do not always form a harmonic pair.
\begin{proposition}
	\label{prop:one-implies-both}
	Let $(\varphi,\psi)$ be a harmonic pair on a Riemannian manifold $M$.
	\begin{enumerate}
		\item[(a)] If $\varphi$ is a harmonic immersion, then $\psi$ is harmonic.
		\item[(b)] If $\psi$ is a harmonic immersion , then $\varphi$ is harmonic.
	\end{enumerate}
	Moreover, in both cases, if $M$ is connected manifold, $q$ is constant.
\end{proposition}

\begin{proof}
	(a) Substituting $\tau(\varphi)=0$ into the first equation of
	\eqref{eq:system} gives
	\[
	d\varphi(\grad_g q)=0 .
	\]
	Since $d\varphi_x\colon T_xM\to T_{\varphi(x)}N$ is injective for every $x\in M$,
	we get $\grad_g q(x)\in\ker d\varphi_x=\{0\}$ for every $x$, i.e.\ $\grad_g q\equiv0$.
	The second equation of \eqref{eq:system} then reads $\tau(\psi)+d\psi(0)=0$,
	i.e.\ $\tau(\psi)=0$.
	
	(b) Substituting $\tau(\psi)=0$ into the second equation of \eqref{eq:system} gives
	\[
	d\psi(\grad_g q)=0 .
	\]
	Since $d\psi_x$ is injective for every $x\in M$, $\grad_g q\equiv0$.
	The first equation of \eqref{eq:system} becomes
	\[
	(1+q)\,\tau(\varphi)=0 .
	\]
	Since $q>0$, we have $1+q>1>0$, hence $\tau(\varphi)=0$.

\end{proof} In both cases we have shown that $\grad_g q\equiv 0$, so $q$ is
constant because $M$ is connected
%
%
%
	\section{Examples of harmonic pairs}
	\label{sec:example}
	\begin{example}	\label{ex:both-nonharmonic}		
		Let $c$ be the solution of
		\begin{equation}\label{eq:c-ode-light}
			c''=c\,\frac{(1+\kappa)+s}{(1+\kappa)-s}=c\,\frac{(1+\kappa)+s}{D},
			\qquad c(0)=c'(0)=\dfrac12 ,
		\end{equation} where \[
		\mu:=c'^2+c^2,\qquad \kappa:=-\log\mu,\qquad s:=\dfrac{2c'^2}{\mu},\qquad
		D:=(1+\kappa)-s ,
		\]
		defined on the maximal open interval $I\ni0$ on which
		\[
		c>0,\qquad c'>0,\qquad \mu<1,\qquad D>0 .
		\]
		Let $M=\R\times I$ be endowed with the Euclidean metric,
		$a(y)=\displaystyle\int_0^y e^{-\kappa(t)}\,dt$, $\mathbf e_r(x)=(\cos x,\sin x)$ and
		\[
		\varphi(x,y)=c(y)\,\mathbf e_r(x),\qquad \psi(x,y)=(a(y),0),\qquad
		\varphi,\psi\colon M\to\R^2 .
		\]
		Then $u> w>0$ and $q=\kappa>0$ on $M$, $(\varphi,\psi)$ is a harmonic pair

	\end{example}
	
	\begin{proof}
		By the Cauchy–Lipschitz theorem, the solution $c$ exists, is unique, and is smooth near $0$, so the maximal open interval $I \ni 0$ above is well defined.
		\medskip
		
		Denote $\mathbf e_\theta=(-\sin x,\cos x)$. \\
		For $\varphi=c(y)\,\mathbf e_r(x)$:
		\[
		\varphi_x=c\,\mathbf e_\theta,\quad \varphi_{xx}=-c\,\mathbf e_r,\quad
		\varphi_y=c'\,\mathbf e_r,\quad \varphi_{yy}=c''\,\mathbf e_r,
		\]
		hence
		\[
		\tau(\varphi)=(c''-c)\,\mathbf e_r,\qquad u=|d\varphi|^2=c^2+c'^2=\mu .
		\]
		For $\psi=(a(y),0)$, with $a'=e^{-\kappa}$ and $a''=-\kappa' e^{-\kappa}$:
		\[
		\psi_x=0,\quad \psi_y=(a',0),\quad \psi_{yy}=(a'',0),
		\]
		hence
		\[
		\tau(\psi)=(-\kappa'e^{-\kappa},0),\qquad w=|d\psi|^2=a'^2=e^{-2\kappa}=\mu^2 .
		\]
		
		\medskip
		Since $e^{-\kappa}=\mu$, we get $u=\mu$ and $w=\mu^2$, so
		\[
		\frac uw=\frac1\mu=e^{\kappa},\qquad q=\log\frac uw=\kappa .
		\]
		On $I$ we have $0<\mu<1$, hence $q=\kappa>0$ and $u=\mu>\mu^2=w>0$.
		Moreover $q=\kappa$ depends only on $y$, so $\grad_g q=\kappa'\,\partial_y$, and
		since $\mu'=2c'c''+2cc'=2c'(c''+c)$,
		\begin{equation}\label{eq:kappa-prime}
			\kappa'=-\frac{\mu'}{\mu}=-\frac{2c'(c''+c)}{\mu}.
		\end{equation}
		
		\medskip
		We have $d\psi(\grad_g q)=\kappa'\,\psi_y=(\kappa'e^{-\kappa},0)$, so
		\[
		\tau(\psi)+d\psi(\grad_g q)=(-\kappa'e^{-\kappa}+\kappa'e^{-\kappa},0)=0 .
		\]
		
		\medskip
		We have $d\varphi(\grad_g q)=\kappa'\varphi_y=\kappa'c'\,\mathbf e_r$, so
		\[
		(1+\kappa)\tau(\varphi)+d\varphi(\grad_g q)
		=\Bigl[(1+\kappa)(c''-c)+\kappa'c'\Bigr]\mathbf e_r .
		\]
		
		\[
		(1+\kappa)(c''-c)+\kappa'c'
		=c''\bigl[(1+\kappa)-s\bigr]-c\bigl[(1+\kappa)+s\bigr]
		=c''D-c\bigl[(1+\kappa)+s\bigr]=0
		\]
		We conclude that $(\varphi,\psi)$ is a harmonic pair.
			\end{proof}
		\begin{remark}
		A harmonic pair does not always have harmonic components.
\\
		Indeed, in the previous example,	We have $\tau(\varphi)\neq0$ iff $c''\neq c$, and $\tau(\psi)\neq0$ iff $\kappa'\neq0$.
		Since $c''D=c\,[(1+\kappa)+s]$ and $(1+\kappa)+s=D+2s$,
		\[
		c''-c=\frac{c\,[(1+\kappa)+s-D]}{D}=\frac{2cs}{D}=\frac{4c\,c'^2}{\mu\,D}.
		\]
		On $I$ we have $c>0$, $c'>0$, $\mu>0$ and $D>0$, hence
		\[
		c''-c>0\quad\text{on }I,
		\]
		so $\tau(\varphi)\neq0$ at every point of $M=\R\times I$. Moreover
		$c''>c>0$ gives $c''+c>0$, and by \eqref{eq:kappa-prime},
		\[
		\kappa'=-\frac{2c'(c''+c)}{\mu}<0\quad\text{on }I,
		\]
		so $\tau(\psi)\neq0$ at every point of $M$.
		\end{remark}

\begin{example}\label{ex:nonconstant-q}
\textcolor{blue}{	Let $M=\mathbb{R}^3$ with coordinates $(x,y,z)$ and the metric
	\[
	g=dx^2+dy^2+e^{2x^2}dz^2 .
	\]
	Define
	\[
	\varphi:(M,g)\to\mathbb{R}^2,\ \ \varphi(x,y,z)=(y,z),
	\qquad
	\psi:(M,g)\to\mathbb{R},\ \ \psi(x,y,z)=y .
	\]
	Then $\varphi$ and $\psi$ are both harmonic, and $(\varphi,\psi)$ is a harmonic pair
}
\end{example}

\begin{proof}
	We have $\sqrt{\det g}=e^{x^2}$, $g^{xx}=g^{yy}=1$ and $g^{zz}=e^{-2x^2}$.
	For a function $f=f(y,z)$ ,
	\[
	\Delta_g f
	=\frac{1}{e^{x^2}}\Big[\partial_y\big(e^{x^2}f_y\big)
	+\partial_z\big(e^{x^2}e^{-2x^2}f_z\big)\Big]
	=f_{yy}+e^{-2x^2}f_{zz}.
	\]
	In particular $\Delta_g y=\Delta_g z=0$.We get
	\[
	\tau(\varphi)=(\Delta_g y,\Delta_g z)=0,\qquad \tau(\psi)=\Delta_g y=0 ,
	\]
	so $\varphi$ and $\psi$ are harmonic.
	Next we compute the densities:
	\[
	|d\varphi|^2=g^{yy}+g^{zz}=1+e^{-2x^2},\qquad |d\psi|^2=g^{yy}=1 ,
	\]
	hence
	\[
	q=\log\frac{|d\varphi|^2}{|d\psi|^2}=\log\!\big(1+e^{-2x^2}\big)>0 .
	\]
	Thus $q$ depends only on $x$, and since $g^{xx}=1$,
	\[
	\grad_g q=q'(x)\,\partial_x,\qquad
	q'(x)=-\frac{4x\,e^{-2x^2}}{1+e^{-2x^2}} .
	\]
	Finally, $\varphi$ and $\psi$ do not depend on $x$, so
	$d\varphi(\partial_x)=d\psi(\partial_x)=0$, and therefore
	\[
	d\varphi(\grad_g q)=0,\qquad d\psi(\grad_g q)=0 .
	\]
	Using $\tau(\varphi)=\tau(\psi)=0$, both equations of system~\eqref{eq:system} hold:
	\[
	(1+q)\,\tau(\varphi)+d\varphi(\grad_g q)=0,\qquad
	\tau(\psi)+d\psi(\grad_g q)=0 .
	\]
	Hence $(\varphi,\psi)$ is a harmonic pair.
\end{proof}

	\section{Bochner type and integral formulas for harmonic pairs}
	\label{sec:bochner}
	
	We apply the Bochner--Weitzenb\"ock formula \eqref{eq:bochner-general},  to a harmonic pair $(\varphi,\psi)$. Throughout, $B_\psi:=\psi^*h$ and $B_\varphi:=\varphi^*h$, so that $w=\tr_g B_\psi$ and $u=\tr_g B_\varphi$.

	\subsection{Bochner type Formulas}
	
	\begin{proposition}
		\label{prop:bochner-w}
		For a harmonic pair $(\varphi,\psi)$,
		\begin{align}
			\label{eq:bochner-w}
			\dfrac{1}{2}\Delta w =\;& |\nabla d\psi|^2 + \mathrm{Ric}^M(d\psi,d\psi) - R^N(d\psi,d\psi,d\psi,d\psi) \notag\\
			&- \dfrac12 g\big(\grad_g w,\grad_g q\big) - g\big(\mathrm{Hess}\,q, B_\psi\big).
		\end{align}
	\end{proposition}
	
	\begin{proof}
		Since $(\varphi,\psi)$ is a harmonic pair, the map $\psi$ satisfies the second equation of system \eqref{eq:system}:
		\[
		\tau(\psi) = -d\psi(\grad_g q).
		\]
By definition of the second fundamental form $\nabla d\psi$,
		\[
		\nabla^\psi_{e_i}\bigl(d\psi(\grad_g q)\bigr)=(\nabla d\psi)(e_i,\grad_g q)+d\psi\bigl(\nabla^M_{e_i}\grad_g q\bigr),
		\]
		 we have
		\[
		\nabla_{e_i}^\psi \tau(\psi) = -\nabla_{e_i}^\psi \big(d\psi(\grad_g q)\big) = - (\nabla d\psi)(e_i, \grad_g q) - d\psi\left( \nabla^M_{e_i} \grad_g q \right).
		\]
		Taking the inner product with $d\psi(e_i)$ and summing over $i=1,\dots,m$, we obtain
		\begin{equation}
			\label{eq:grad-tau-split}
			h( \nabla^\psi \tau(\psi), d\psi ) = -\sum_{i=1}^m h\Big((\nabla d\psi)(e_i, \grad_g q), \, d\psi(e_i)\Big) - \sum_{i=1}^m h\Big(d\psi(\nabla^M_{e_i} \grad_g q), \, d\psi(e_i)\Big).
		\end{equation}
		By the symmetry of $\nabla d\psi$ and the compatibility of $\nabla^\psi$ with $h$,
		\begin{align*}
			\sum_{i=1}^m h\Big((\nabla d\psi)(e_i, \grad_g q), \, d\psi(e_i)\Big) &= \sum_{i=1}^m h\Big((\nabla d\psi)(\grad_g q, e_i), \, d\psi(e_i)\Big) \\
			&= \dfrac{1}{2}\, (\grad_g q)\bigl(w\bigr) \\
			&= \dfrac{1}{2} g(\grad_g q, \grad_g w).
		\end{align*}
		Since 
		\(
		\displaystyle\nabla^M_{e_i}\grad_g q
		=
		\sum_{j=1}^m (\Hess q)(e_i,e_j)\,e_j
		\), we have
		\begin{align*}
			\sum_{i=1}^m h\Big(d\psi(\nabla^M_{e_i} \grad_g q), \, d\psi(e_i)\Big) &= \sum_{i,j=1}^m (\mathrm{Hess}\,q)(e_i,e_j) \, h(d\psi(e_j), d\psi(e_i)) \\
			&= \sum_{i,j=1}^m (\mathrm{Hess}\,q)(e_i,e_j) \, B_\psi(e_i,e_j) \\
			&= g( \mathrm{Hess}\,q, B_\psi ).
		\end{align*}
		
		Substituting into \eqref{eq:grad-tau-split} gives
		\[
		h\big( \nabla^\psi \tau(\psi), d\psi \big)
		= -\dfrac{1}{2}\, g\big(\grad_g w,\grad_g q\big) - g\big(\mathrm{Hess}\,q, B_\psi\big).
		\]
		Substituting this into the general Bochner--Weitzenb\"ock formula \eqref{eq:bochner-general} gives \eqref{eq:bochner-w}.
	\end{proof}
	
	\begin{proposition}
		\label{prop:bochner-u}
		For a harmonic pair $(\varphi,\psi)$,
		\begin{align}
			\label{eq:bochner-u}
			\dfrac12\Delta u =& |\nabla d\varphi|^2 + \mathrm{Ric}^M(d\varphi,d\varphi) - R^N(d\varphi,d\varphi,d\varphi,d\varphi) + \dfrac{|d\varphi(\grad_g q)|^2}{(1+q)^2} -\nonumber\\& \dfrac{g\big(\grad u,\grad_g q\big)}{2(1+q)} - \dfrac{g\big(\mathrm{Hess}\,q, B_\varphi\big)}{1+q}.
		\end{align}
	\end{proposition}
	\begin{proof}
		Define
		\[
		p:=\frac{1}{1+q}.
		\]
		The first equation of the system~\eqref{eq:system} then reads
		\[
		\tau(\varphi)=-p\,d\varphi(\grad_g q).
		\]
		Differentiating along $e_i$ gives
		\[
		\nabla^\varphi_{e_i}\tau(\varphi)
		=
		-(e_i(p))\,d\varphi(\grad_g q)
		-p\,\nabla^\varphi_{e_i}\bigl(d\varphi(\grad_g q)\bigr).
		\]
		For the pull-back connection $\nabla^\varphi$,
		\[
		\nabla^\varphi_{e_i}\bigl(d\varphi(\grad_g q)\bigr)
		=
		(\nabla d\varphi)(e_i,\grad_g q)
		+d\varphi(\nabla^M_{e_i}\grad_g q),
		\]
		so that
		\[
		\nabla^\varphi_{e_i}\tau(\varphi)
		=
		-(e_i (p))\,d\varphi(\grad_g q)
		-p\,(\nabla d\varphi)(e_i,\grad_g q)
		-p\,d\varphi(\nabla^M_{e_i}\grad_g q).
		\]
		
		Taking the inner product with $d\varphi(e_i)$ and summing over $i=1,\dots,m$, we obtain
		\begin{equation}
			\label{eq:grad-tau-phi-split}
			\begin{aligned}
				h( \nabla^\varphi\tau(\varphi),d\varphi)
				=&\;
				-\sum_{i=1}^m (e_i (p))\,
				h\bigl(d\varphi(\grad_g q),d\varphi(e_i)\bigr)\\
				&\;
				-p\sum_{i=1}^m
				h\bigl((\nabla d\varphi)(e_i,\grad_g q),d\varphi(e_i)\bigr)\\
				&\;
				-p\sum_{i=1}^m
				h\bigl(d\varphi(\nabla^M_{e_i}\grad_g q),d\varphi(e_i)\bigr).
			\end{aligned}
		\end{equation}
		\medskip
		Since $p=(1+q)^{-1}$, we have
		\[
		\grad_g (p)=-p^2\grad_g (q),
		\qquad
		e_i (p)=-p^2\,g(\grad_g (q),e_i).
		\]
		Hence
		\[
		\begin{aligned}
			-\sum_{i=1}^m (e_i (p))\,
			h\bigl(d\varphi(\grad_g q),d\varphi(e_i)\bigr)
			&=
			p^2\sum_{i=1}^m g(\grad_g q,e_i)\,
			h\bigl(d\varphi(\grad_g q),d\varphi(e_i)\bigr)\\
			&=
			p^2\,h\bigl(d\varphi(\grad_g q),d\varphi(\grad_g q)\bigr)\\
			&=
			p^2\,|d\varphi(\grad_g q)|^2.
		\end{aligned}
		\]
		
		\medskip
		By the symmetry of the second fundamental form, the compatibility of $\nabla^\varphi$ with $h$ and the definition of the energy density $u=|d\varphi|^2$,
		\[
		\begin{aligned}
			-p\sum_{i=1}^m
			h\bigl((\nabla d\varphi)(e_i,\grad_g q),d\varphi(e_i)\bigr)
			&=
			-\frac{p}{2}\,(\grad_g q)(u)\\
			&=
			-\frac{p}{2}\,g(\grad_g q,\grad_g u).
		\end{aligned}
		\]
		
		\medskip
		Since 
		\(
		\displaystyle\nabla^M_{e_i}\grad_g q
		=
		\sum_{j=1}^m (\Hess q)(e_i,e_j)\,e_j
		\), we have
		\[
		\begin{aligned}
			-p\sum_{i=1}^m
			h\bigl(d\varphi(\nabla^M_{e_i}\grad_g q),d\varphi(e_i)\bigr)
			&=
			-p\sum_{i,j=1}^m (\Hess q)(e_i,e_j)\,
			h\bigl(d\varphi(e_j),d\varphi(e_i)\bigr)\\
			&=
			-p\sum_{i,j=1}^m (\Hess q)(e_i,e_j)\,B_\varphi(e_i,e_j)\\
			&=
			-p\,g( \Hess q,B_\varphi).
		\end{aligned}
		\]
		
		\medskip
		
		Substituting these into~\eqref{eq:grad-tau-phi-split}, we obtain
		\[
		h\big(\nabla^\varphi\tau(\varphi),d\varphi\big)
		=
		\frac{|d\varphi(\grad_g q)|^2}{(1+q)^2}
		-\frac{g\big(\grad_g u,\grad_g q\big)}{2(1+q)}
		-\frac{g\big(\Hess q,B_\varphi\big)}{1+q}.
		\]
		
		Substituting this expression into the general Bochner--Weitzenb\"ock formula~\eqref{eq:bochner-general} gives~\eqref{eq:bochner-u}.
	\end{proof}
	
	\begin{corollary}
		\label{cor:bochner-q}
		For a harmonic pair $(\varphi,\psi)$,
		\begin{align}
			\label{eq:bochner-q}
			\Delta q ={}& \frac{2|\nabla d\varphi|^2}{u} - \frac{2|\nabla d\psi|^2}{w} + \frac{2\,\mathrm{Ric}^M(d\varphi,d\varphi)}{u} - \frac{2\,\mathrm{Ric}^M(d\psi,d\psi)}{w} \notag\\
			&- \frac{2R^N(d\varphi,d\varphi,d\varphi,d\varphi)}{u} + \frac{2R^N(d\psi,d\psi,d\psi,d\psi)}{w} \notag\\
			&+ \frac{2|d\varphi(\grad_g q)|^2}{u(1+q)^2} - \frac{g\big(\grad u,\grad q\big)}{u(1+q)} + \frac{g\big(\grad w,\grad q\big)}{w} \notag\\
			&- \frac{2\,g\big(\mathrm{Hess}\,q,B_\varphi\big)}{u(1+q)} + \frac{2\,g\big(\mathrm{Hess}\,q,B_\psi\big)}{w} - \frac{|\grad u|^2}{u^2} + \frac{|\grad w|^2}{w^2}.
		\end{align}
	\end{corollary}
	
	\begin{proof}
		Since $q = \log u - \log w$, applying the Laplacian chain rule to both terms yields
		\begin{equation}
			\label{eq:delta-q-expansion}
			\Delta q = \Delta(\log u) - \Delta(\log w) = \dfrac{\Delta u}{u} - \dfrac{|\grad_g u|^2}{u^2} - \dfrac{\Delta w}{w} + \dfrac{|\grad_g w|^2}{w^2}.
		\end{equation}
		
		Dividing the Bochner formula \eqref{eq:bochner-u} for $\dfrac{1}{2}\Delta u$ by $\dfrac{u}{2}$, we obtain
		\begin{align}
			\label{eq:delta-u-over-u}
			\dfrac{\Delta u}{u} ={}& \frac{2|\nabla d\varphi|^2}{u} + \dfrac{2\,\mathrm{Ric}^M(d\varphi,d\varphi)}{u} - \dfrac{2R^N(d\varphi,d\varphi,d\varphi,d\varphi)}{u} \notag\\
			&+ \dfrac{2|d\varphi(\grad_g q)|^2}{u(1+q)^2} - \dfrac{g\big(\grad u,\grad_g q\big)}{u(1+q)} - \dfrac{2\,g\big(\mathrm{Hess}\,q,B_\varphi\big)}{u(1+q)}.
		\end{align}
		
		Similarly, dividing the Bochner formula \eqref{eq:bochner-w} for $\dfrac{1}{2}\Delta w$ by $\dfrac{w}{2}$, we obtain
		\begin{align}
			\label{eq:delta-w-over-w}
			\dfrac{\Delta w}{w} ={}& \dfrac{2|\nabla d\psi|^2}{w} + \dfrac{2\,\mathrm{Ric}^M(d\psi,d\psi)}{w} - \dfrac{2R^N(d\psi,d\psi,d\psi,d\psi)}{w} \notag\\
			&- \dfrac{g\big(\grad w,\grad_g q\big)}{w} - \dfrac{2\,g\big(\mathrm{Hess}\,q,B_\psi\big)}{w}.
		\end{align}
		
		Substituting \eqref{eq:delta-u-over-u} and \eqref{eq:delta-w-over-w} into \eqref{eq:delta-q-expansion} and combining like terms gives \eqref{eq:bochner-q}.
	\end{proof}
	
	\subsection{Integral formulas for harmonic pairs}
	\label{subsec:integrated-identities}
	
	Assume now that $M$ is a compact Riemannian manifold without boundary.
	
	\begin{lemma}
		\label{lem:div-Bpsi}
		Let $\psi\colon (M,g)\to (N,h)$ be a smooth map with a compact without boundary $M$.
			If $\psi$ satisfies the critical equation
		\begin{equation}
			\label{eq:critical-psi}
			\tau(\psi)=-d\psi(\grad_g q)
		\end{equation}
		then
		\begin{equation}
			\label{eq:main-identity}
			\int_M g( \Hess q,B_\psi)\,dv_g
			=
			\int_M |d\psi(\grad_g q)|^2\,dv_g
			-\frac12\int_M g( \grad_g w,\grad_g q)\,dv_g.
		\end{equation}
	\end{lemma}
	
	\begin{proof}
		
		\medskip
		
		Assume that $\psi$ satisfies~\eqref{eq:critical-psi}.
		By the integration-by-parts formula for the Hessian, since $B_\psi$ is a smooth symmetric $2$-tensor,
		\[
		\int_M g\big(\Hess q,B_\psi\big)\,dv_g
		= -\int_M g\big(\grad_g q,\operatorname{div}B_\psi\big)\,dv_g
		= -\int_M (\operatorname{div}B_\psi)(\grad_g q)\,dv_g.
		\]
		Using~\eqref{eq:div-B} with $X=\grad_g q$ and the critical equation~\eqref{eq:critical-psi},
		\[
		\begin{aligned}
			(\operatorname{div}B_\psi)(\grad_g q)
			&= h\bigl(\tau(\psi),d\psi(\grad_g q)\bigr)
			+ \frac12\,g\big(\grad_g w,\grad_g q\big) \\
			&= h\bigl(-d\psi(\grad_g q),d\psi(\grad_g q)\bigr)
			+ \frac12\,g\big(\grad_g w,\grad_g q\big) \\
			&= -|d\psi(\grad_g q)|^2
			+ \frac12\,g\big(\grad_g w,\grad_g q\big).
		\end{aligned}
		\]
		Substituting this into the previous identity, we obtain
		\[
		\int_M g\big(\Hess q,B_\psi\big)\,dv_g
		= \int_M |d\psi(\grad_g q)|^2\,dv_g
		- \frac12\int_M g\big(\grad_g w,\grad_g q\big)\,dv_g,
		\]
		which is~\eqref{eq:main-identity}.
	\end{proof}
	
	Integrating the Bochner formula \eqref{eq:bochner-w} over $M$, the two $g( \grad w, \grad q)$ contributions cancel exactly, giving:

	\begin{proposition}
		\label{prop:integrated-w}
		For a harmonic pair $(\varphi,\psi)$ on a compact manifold $M$ without boundary,
		\begin{equation}
			\label{eq:integrated-w}
			\int_M \Big( |\nabla d\psi|^2 + \mathrm{Ric}^M(d\psi,d\psi) - R^N(d\psi,d\psi,d\psi,d\psi) \Big) \, dv_g = \int_M |d\psi(\grad_g q)|^2 \, dv_g.
		\end{equation}
	\end{proposition}
	
	\begin{proof}
		Since $M$ is compact without boundary, the integral of the Laplacian of any smooth function vanishes by the divergence theorem:
		\[
		\int_M \Delta w \, dv_g = 0.
		\]
		Integrating the Bochner formula \eqref{eq:bochner-w} over $M$ thus yields
		\begin{align}
			\label{eq:bochner-w-integrated-step1}
			0 = \int_M \Big( &|\nabla d\psi|^2 + \mathrm{Ric}^M(d\psi,d\psi) - R^N(d\psi,d\psi,d\psi,d\psi) \notag\\
			&- \dfrac{1}{2}\, g\big(\grad_g w, \grad_g q\big) - g\big(\mathrm{Hess}\,q, B_\psi\big) \Big) \, dv_g.
		\end{align}
		Applying integration by parts to the Hessian term as above gives
		\begin{equation}
			\label{eq:hessian-b-psi-integrated}
			\int_M g( \mathrm{Hess}\,q, B_\psi) \, dv_g = \int_M |d\psi(\grad_g q)|^2 \, dv_g - \dfrac{1}{2} \int_M g( \grad_g w, \grad_g q) \, dv_g.
		\end{equation}
		
		Substituting \eqref{eq:hessian-b-psi-integrated} into \eqref{eq:bochner-w-integrated-step1} completes the proof of \eqref{eq:integrated-w}.
	\end{proof}
	\begin{corollary}\label{cor:conformal-psi}
Let $(\varphi,\psi)$ be a harmonic pair on a compact manifold $M$ without boundary, and assume that $\psi$ is a conformal immersion, $B_\psi:=\psi^*h=\rho\,g$ with $\rho>0$. Then
		\begin{equation}\label{Eq: c1}
			\int_M \Big( |\nabla d\psi|^2 + \mathrm{Ric}^M(d\psi,d\psi) - R^N(d\psi,d\psi,d\psi,d\psi) \Big)\,dv_g
		\ \le\ \frac{(m-2)^2}{4}\int_M\frac{|\grad_g\rho|^2}{\rho}\,dv_g .
		\end{equation}
	
	\end{corollary}
	
	\begin{proof}	We have $w=m\rho$, $g(\Hess q,B_\psi)=\rho\,\Delta q$ and $|d\psi(\grad_g q)|^2=\rho|\grad_g q|^2$. Since
		$\displaystyle\int_M\rho\,\Delta q\,dv_g=-\int_M g(\grad_g\rho,\grad_g q)\,dv_g$, identity \eqref{eq:main-identity} becomes
		\begin{equation}
			\label{eq:conformal-id}
			\int_M\rho\,|\grad_g q|^2\,dv_g
			=\frac{m-2}{2}\int_M g(\grad_g\rho,\grad_g q)\,dv_g .
		\end{equation}\\
	Let  $A:=\displaystyle\int_M\rho|\grad_g q|^2dv_g$. By \eqref{eq:conformal-id} and the Cauchy--Schwarz inequality,
	\begin{eqnarray*}
		A&=&\frac{m-2}{2}\int_M g(\grad_g\rho,\grad_g q)\,dv_g
		\\&=& \frac{m-2}{2}\int_M g\bigg(\dfrac{\grad_g\rho}{\sqrt{\rho}},\sqrt{\rho}\grad_g q\bigg)\,dv_g\\&\leq& \frac{|m-2|}{2}\bigg(\int_M g\bigg(\dfrac{\grad_g\rho}{\sqrt{\rho}},\dfrac{\grad_g\rho}{\sqrt{\rho}}\bigg)\,dv_g\bigg)^{\frac{1}{2}}.\bigg(\int_M g\bigg(\sqrt{\rho}\grad_g q,\sqrt{\rho}\grad_g q\bigg)\,dv_    g\bigg)^{\frac{1}{2}}	\\A&\leq& \frac{|m-2|}{2}A^{\frac{1}{2}}\bigg(\int_M g\bigg(\dfrac{\grad_g\rho}{\sqrt{\rho}},\dfrac{\grad_g\rho}{\sqrt{\rho}}\bigg)\,dv_g\bigg)^{\frac{1}{2}}.\end{eqnarray*}
	If $A=0$ there is nothing to prove; otherwise, dividing by $A^{1/2}$, we obtain		
		\begin{eqnarray*}	A	&\leq &\dfrac{(m-2)^2}{4}\displaystyle\int_M\frac{|\grad_g\rho|^2}{\rho}\,dv_g
	\end{eqnarray*}
	Hence (\ref{Eq: c1}) holds. 	\end{proof}
\begin{corollary}\label{cor:ricci-psi}
	
		Let $M$ be compact without boundary with $\mathrm{Ric}^M\ge r\,g$, $r>0$, and let
		$N$ have sectional curvature $K^N\le0$. If $(\varphi,\psi)$ is a harmonic pair with
		$\psi$ a conformal immersion, $\psi^*h=\rho\,g$, $\rho>0$, then
	\begin{equation}	
		m\,r\int_M\rho\,dv_g\le\frac{(m-2)^2}{4}\int_M\frac{|\grad_g\rho|^2}{\rho}\,dv_g .
	\end{equation}
		In particular, if $m=2$, no such harmonic pair exists.
\end{corollary}
	
	\begin{proof} Since $\psi^*h=\rho g$ and  $\mathrm{Ric}^M\ge rg$,
			then $$\mathrm{Ric}^M(d\psi,d\psi)=\sum_{i=1}^{m} \rho\,\mathrm{Ric}^M(e_i,e_i)\ \ge\ \sum_{i=1}^{m} \rho\, r = m\,r\,\rho .$$			
			 and  	since $K^N\le0$, $-R^N(d\psi,d\psi,d\psi,d\psi)\ge0$, and $|\nabla d\psi|^2\ge0$, \eqref{Eq: c1} gives	\[
			m\,r\int_M\rho\,dv_g\ \le\ \frac{(m-2)^2}{4}\int_M\frac{|\grad_g\rho|^2}{\rho}\,dv_g ,
			\]If $m=2$, we obtain $\rho\leq 0$ (impossible), then there is not a harmonics pair. 	\end{proof}

	\begin{proposition}
		\label{prop:integrated-u}
		Let $(M,g)$ be a compact Riemannian manifold without boundary and let
		$(\varphi,\psi)$ be a harmonic pair. Then
		\begin{equation}
			\label{eq:integrated-u}
			\int_M\Big(|\nabla d\varphi|^2 + \mathrm{Ric}^M(d\varphi,d\varphi)
			- R^N(d\varphi,d\varphi,d\varphi,d\varphi)\Big)\,dv_g
			= \int_M \frac{|d\varphi(\grad_g q)|^2}{(1+q)^2}\,dv_g.
		\end{equation}
	\end{proposition}
	\begin{proof}
		Since $M$ is compact without boundary, $\displaystyle\int_M \Delta u\,dv_g=0$. Integrating the
		Bochner formula~\eqref{eq:bochner-u} over $M$ yields
		\begin{align}
			\label{eq:bo-u-integrated}
			0 = \int_M \Big(
			& |\nabla d\varphi|^2 + \mathrm{Ric}^M(d\varphi,d\varphi)
			- R^N(d\varphi,d\varphi,d\varphi,d\varphi) \nonumber \\
			& + p^2 |d\varphi(\grad_g q)|^2
			- \frac{p}{2}\, g\big(\grad_g u, \grad_g q\big)
			- p\, g\big(\Hess q, B_\varphi\big)
			\Big)\,dv_g,
		\end{align}
		
		\medskip
		By the integration-by-parts formula for the Hessian, since $pB_\varphi$ is a smooth symmetric $2$-tensor,  we have
		\[
		\int_M p\,g( \Hess q, B_\varphi)\,dv_g
		= -\int_M g( \grad_g q, \operatorname{div}(pB_\varphi))\,dv_g.
		\]
		\[
		\operatorname{div}(pB_\varphi)(X)
		= B_\varphi(\grad_g p, X) + p\,(\operatorname{div}B_\varphi)(X).
		\]
		Since $\grad_g p = -p^2 \grad_g q$, we obtain
		\[
		B_\varphi(\grad_g p, \grad_g q)
		= -p^2 |d\varphi(\grad_g q)|^2.
		\]
		Moreover, by Lemma~\ref{lem:divB}, formula~\eqref{eq:div-B}, applied to $\varphi$ 		with $X=\grad_g q$,
		\[
		(\operatorname{div}B_\varphi)(\grad_g q)
		= h\bigl(\tau(\varphi), d\varphi(\grad_g q)\bigr)
		+ \frac12\, g\big(\grad_g u, \grad_g q\big).
		\]
		Using the first critical equation
		$\tau(\varphi) = -p\,d\varphi(\grad_g q)$, we get
		\[
		p\,(\operatorname{div}B_\varphi)(\grad_g q)
		= -p^2 |d\varphi(\grad_g q)|^2
		+ \frac{p}{2}\, g\big(\grad_g u, \grad_g q\big).
		\]
		Summing both, we obtain
		\begin{equation}
			\label{eq:div-fBphi}
			\operatorname{div}(pB_\varphi)(\grad_g q)
			= -2p^2 |d\varphi(\grad_g q)|^2
			+ \frac{p}{2}\, g\big(\grad_g u, \grad_g q\big).
		\end{equation}
		Consequently,
		\begin{equation}
			\label{eq:hessian-b-phi-integrated}
			\int_M p\, g\big(\Hess q, B_\varphi\big)\,dv_g
			= 2\int_M p^2 |d\varphi(\grad_g q)|^2\,dv_g
			- \frac12 \int_M p\, g\big(\grad_g u, \grad_g q\big)\,dv_g.
		\end{equation}
		
		\medskip
		Inserting~\eqref{eq:hessian-b-phi-integrated} into~\eqref{eq:bo-u-integrated},
		the terms involving $g(\grad_g u, \grad_g q)$ cancel:
		\[
		-\frac12 \int_M p\, g\big(\grad_g u, \grad_g q\big)
		- \Bigl(-\frac12 \int_M p\, g\big(\grad_g u, \grad_g q\big)\Bigr) = 0.
		\]
		The terms involving $p^2|d\varphi(\grad_g q)|^2$ combine as
		\[
		\int_M p^2 |d\varphi(\grad_g q)|^2
		- 2\int_M p^2 |d\varphi(\grad_g q)|^2
		= -\int_M p^2 |d\varphi(\grad_g q)|^2.
		\]
		Thus~\eqref{eq:bo-u-integrated} becomes
		\[
		0 = \int_M \Big(
		|\nabla d\varphi|^2 + \mathrm{Ric}^M(d\varphi,d\varphi)
		- R^N(d\varphi,d\varphi,d\varphi,d\varphi)
		\Big)\,dv_g
		- \int_M p^2 |d\varphi(\grad_g q)|^2\,dv_g.
		\]
		Since $p=(1+q)^{-1}$, this is precisely~\eqref{eq:integrated-u}.
	\end{proof}
\begin{corollary}	\label{cor:conformal-phi}
	Let $(\varphi,\psi)$ be a harmonic pair on a compact manifold $M$ without boundary, and assume that $\varphi$ is a conformal immersion, $B_\varphi=\rho\,g$ with $\rho>0$. Then
	\[
	\int_M \Big( |\nabla d\varphi|^2 + \mathrm{Ric}^M(d\varphi,d\varphi) - R^N(d\varphi,d\varphi,d\varphi,d\varphi) \Big)\,dv_g
	\ \le\ \frac{(m-2)^2}{4}\int_M\frac{|\grad_g\rho|^2}{\rho}\,dv_g .
	\]
	If moreover $m=2$ and $M$ is connected, then $\varphi$ is a minimal immersion and $\psi$ is harmonic.
\end{corollary}

\begin{proof}
	We have $u=m\rho$, $g(\Hess q,B_\varphi)=\rho\,\Delta q$ and $|d\varphi(\grad_g q)|^2=\rho|\grad_g q|^2$. Moreover
	$\displaystyle\int_M p\rho\,\Delta q=-\int_M p\,g(\grad_g\rho,\grad_g q)+\int_M p^2\rho|\grad_g q|^2$. Inserting this in \eqref{eq:hessian-b-phi-integrated} (with $\grad_g u=m\grad_g\rho$) gives
	\[
	\int_M p^2\rho\,|\grad_g q|^2\,dv_g=\frac{m-2}{2}\int_M p\,g(\grad_g\rho,\grad_g q)\,dv_g .
	\]
	By \eqref{eq:integrated-u}, the left-hand integral of the claim equals $A:=\displaystyle\int_M p^2\rho|\grad_g q|^2dv_g$, and by Cauchy--Schwarz
	\[
	A\le\frac{|m-2|}{2}\,A^{1/2}\Bigl(\int_M\frac{|\grad_g\rho|^2}{\rho}\,dv_g\Bigr)^{1/2},
	\]
	which gives the inequality. If $m=2$, then $A=0$, so $\grad_g q\equiv0$ and $q$ is constant. System \eqref{eq:system} gives $\tau(\psi)=0$ and $\tau(\varphi)=0$, and a harmonic conformal immersion of a surface is minimal.
\end{proof}

	\section{Conclusion}
	\label{sec:conclusion}
	
	\noindent We introduced the coupled logarithmic energy $E_{\mathrm{log}}(\varphi,\psi)$ and
	derived the Euler--Lagrange system \eqref{eq:system} that defines harmonic pairs.
	If one of the two maps is a harmonic immersion, then $q$ is constant and both maps
	are harmonic in the classical sense (Proposition~\ref{prop:one-implies-both}). In
	general, however, being a harmonic pair and being a pair of harmonic maps are
	independent properties, as shown by
	Examples~\ref{ex:not-pair}, \ref{ex:both-nonharmonic}
 and~\ref{ex:nonconstant-q}.
	
	We also established Bochner--Weitzenb\"ock formulas for $w$, $u$ and $q$
	(Propositions~\ref{prop:bochner-w} and~\ref{prop:bochner-u}, and
	Corollary~\ref{cor:bochner-q}), together with the corresponding integral formulas
	on compact manifolds without boundary (Propositions~\ref{prop:integrated-w}
	and~\ref{prop:integrated-u}).


\begin{thebibliography}{99}
		
		\bibitem{Ara1999}
		M. Ara, Geometry of $F$-harmonic maps,
		Kodai Math. J. 22 (1999), no. 2, 243--263.
		
		
		\bibitem{AraInstability2001}
		M. Ara, Instability and nonexistence theorems for $F$-harmonic maps,
		Illinois J. Math. 45 (2001), no. 2, 657--679.
		
		\bibitem{AraStability2001}
		M. Ara, Stability of $F$-harmonic maps into pinched manifolds,
		Hiroshima Math. J. 31 (2001), no. 1, 171--181.
		
		\bibitem{Baird2008}
		P. Baird, Stress-energy tensors and the Lichnerowicz Laplacian,
		J. Geom. Phys. 58 (2008), no. 10, 1329--1342.
		
		
		\bibitem{BairWood2003}
		P. Baird and J. C. Wood, Harmonic Morphisms between Riemannian Manifolds,
		London Math. Soc. Monogr., vol. 29, Oxford Univ. Press, 2003.
		
		\bibitem{Deruelle2019}
		A. Deruelle, A relative entropy for expanders of the harmonic map flow,
		Comm. Partial Differential Equations 44 (2019), no. 12, 1481--1541.
		
		
		\bibitem{EellsLemaire1978}
		J. Eells and L. Lemaire, A report on harmonic maps,
		Bull. London Math. Soc. 10 (1978), no. 1, 1--68.
		
		
		\bibitem{EellsSampson1964}
		J. Eells and J. H. Sampson, Harmonic mappings of Riemannian manifolds,
		Amer. J. Math. 86 (1964), 109--160.
		
		\bibitem{Lichnerowicz1970}
		A. Lichnerowicz, Applications harmoniques et variétés kählériennes,
		Symp. Math. III (1970), 341--402.
		
		\bibitem{Petersen2016}
		P. Petersen, Riemannian Geometry, 3rd ed.,
		Grad. Texts in Math., vol. 171, Springer, 2016.
		
		\bibitem{Sampson1978}
		J. H. Sampson, Some properties and applications of harmonic mappings,
		Ann. Sci. École Norm. Sup. (4) 11 (1978), no. 2, 211--228.
		
		
		\bibitem{SchoenYau1976}
		R. Schoen and S. T. Yau, Harmonic maps and the topology of stable hypersurfaces and manifolds with non-negative Ricci curvature,
		Comment. Math. Helv. 51 (1976), no. 1, 333--341.
		
	\end{thebibliography}
\end{document}